\documentclass[11pt,reqno]{amsart}
\usepackage{amsmath,amssymb,amsthm,times,array}
\usepackage[margin=1in]{geometry}

\usepackage{hyperref}

\newtheorem{theorem}{Theorem}[section]
\newtheorem{lemma}[theorem]{Lemma}
\newtheorem{corollary}[theorem]{Corollary}
\theoremstyle{definition}
\newtheorem*{examples}{Examples}
\numberwithin{equation}{section}
\allowdisplaybreaks

\newcommand{\qbin}[2]{\begin{bmatrix}#1\\#2\end{bmatrix}_q}
\newcommand{\tM}{\widetilde{\mathbf M}}
\newcommand{\bl}{\boldsymbol{l}}
\newcommand{\bn}{\mathbf n}
\newcommand{\Z}{\mathbb Z}

\begin{document}

\title[$\vec M$-Versions of the Andrews-Gordon Identities]{Proof of the Polynomial Identity Underlying the $\vec M$-Versions of the Andrews-Gordon Identities}
\author{Alexander Berkovich}
\address{Department of Mathematics, University of Florida, Gainesville, FL 32611, USA}
\email{alexb@ufl.edu}
\author{Aritram Dhar}
\address{Chern Institute of Mathematics, Nankai University, Tianjin 300071, P.R. China}
\email{aritramdhar@gmail.com}
\date{\today}

\begin{abstract}
We prove Conjecture 3.2 of \href{https://arxiv.org/abs/2609.07490}{arXiv:2609.07490}, the polynomial identity underlying the $\vec M$-versions of the Andrews-Gordon identities, for general $\nu$.  Both sides satisfy the same recurrence in $\mathbf u=\bl-\tM$, the same degree bound in $\mathbf u$, and a symmetry exchanging $\mathbf u$ and $\tM$.  These properties reduce the identity to its scalar case, the Berkovich-Paule identity.  As a consequence, the $\vec M$-versions themselves (Conjecture 4.1 of \href{https://arxiv.org/abs/2609.07490}{arXiv:2609.07490}) hold for general $\nu$.  Apart from the Berkovich-Paule identity and the Foda-Quano identification of its scalar factors, the proof uses only the $q$-Pascal rules, a degree estimate, and the behavior of $q$-binomial coefficients under $q\mapsto1/q$.
\end{abstract}

\maketitle

\section{Introduction}

The Andrews-Gordon identities \cite{Andrews,Gordon} admit polynomial analogues due to Foda-Quano \cite{FQ}, Warnaar \cite{Warnaar97}, and Schilling-Warnaar \cite{SW}, as well as variants due to Berkovich and Paule \cite{BP1,BP2}.  In \cite{BD}, we stated a generalization of the principal Berkovich-Paule polynomial identity, allowing independent parameters $M_1\ge M_2\ge\cdots\ge M_\nu\ge0$. We proved it for $\nu=2$ in an appendix using only the $q$-Pascal rules and recorded that its limit yields the $\vec M$-versions of the Andrews-Gordon identities conjectured in \cite[Eq.~(5.7)]{BP2}. Here we prove the generalization for arbitrary $\nu$ by a recurrence-degree-symmetry method.  In particular, the $\nu=2$ case in the appendix of \cite{BD} is subsumed, although its direct $q$-Pascal argument remains of independent interest.

We now employ the standard $q$-Pochhammer notation which will be used throughout the rest of the paper. For any complex variable $a$, we define
\[
(a;q)_\infty=(a)_\infty:=\prod_{j\ge0}(1-aq^j),
\]
and, for any non-negative integer $m$,
\[
(a;q)_m=(a)_m:=\prod_{j\ge0}\frac{1-aq^j}{1-aq^{j+m}}.
\]

We also define the $q$-binomial (Gaussian) coefficient as
\[
{m \brack n}_q:=\begin{cases}\dfrac{(q)_m}{(q)_n(q)_{m-n}}&\text{for }m\ge n\ge0,\\0&\text{otherwise.}\end{cases}
\]

Let $\nu\ge1$, $\bn=(n_1,\dots,n_\nu)\in\Z_{\ge0}^\nu$, and set
\[
N_j=n_j+\cdots+n_\nu,\qquad N_{\nu+1}=0,\qquad
T_j=N_1+\cdots+N_j.
\]
For $\bl=(l_1,\dots,l_\nu)\in\Z_{\ge0}^\nu$, put
\[
L_j=l_j+\cdots+l_\nu,\qquad
S_j(\bl)=L_1+\cdots+L_j=\sum_{k=1}^{\nu}\min(j,k)l_k,
\]
and, for $1\le s\le\nu+1$, define the Schilling-Warnaar fermionic
sum \cite{SW}
\[
G_s(\bl,q)=\sum_{\bn\in\Z_{\ge0}^\nu}
q^{\sum_{j=s}^{\nu}N_j+\sum_{j=1}^{\nu}N_j^2}
\prod_{j=1}^{\nu}\qbin{n_j+S_j(\bl)-\alpha_{j,s-1}-2T_j}{n_j},
\; \alpha_{j,s-1}=\max(0,j-s+1).
\]

Given $M_1\ge\cdots\ge M_\nu\ge0$, define
\[
\tM=(\widetilde M_1,\dots,\widetilde M_\nu),\qquad
\widetilde M_i=M_i-M_{i+1}\ (i<\nu),\qquad \widetilde M_\nu=M_\nu.
\]
Thus $M_j=\widetilde M_j+\cdots+\widetilde M_\nu$.  Conjecture 3.2 of \cite{BD} asserts that, whenever $l_j\ge\widetilde M_j$ for all $j$,
\begin{equation}\label{eq:gen}
\sum_{\bn\in\Z_{\ge0}^\nu}
q^{\sum_jN_j^2-\sum_jM_jN_j}
\prod_{j=1}^{\nu}\qbin{n_j+S_j(\bl)-2T_j}{n_j}
=\sum_{s=1}^{\nu+1}G_s(\bl-\tM,q)G_s(\tM,1/q).
\end{equation}

Write $\mathbf b=\tM$ and $\bl=\mathbf u+\mathbf b$, with $\mathbf u,\mathbf b\in\Z_{\ge0}^\nu$.  The two sides of \eqref{eq:gen} will be denoted
\[
\Lambda(\mathbf u,\mathbf b;q)=
\sum_{\bn\in\Z_{\ge0}^\nu}
q^{\sum_jN_j^2-\sum_jM_jN_j}
\prod_{j=1}^{\nu}\qbin{n_j+S_j(\bl)-2T_j}{n_j},
\]
and
\[
P(\mathbf u,\mathbf b;q)=\sum_{s=1}^{\nu+1}
G_s(\mathbf u,q)G_s(\mathbf b,1/q).
\]

Let $\widetilde F^\nu_s(K,q)$ denote the Foda-Quano polynomial \cite{FQ}. In the notation of \cite{BD},
\[
\widetilde F^\nu_s(K,q)=
\begin{cases}
B^\nu_{s,\nu+1}(K,q), & K+s+\nu\equiv1\pmod2,\\
B^\nu_{2\nu+3-s,\nu+1}(K,q), & \text{otherwise.}
\end{cases}
\]
For $L\equiv s+b\pmod2$, the polynomials $B^\nu_{s,b}(L,q)$ are given by
\begin{align*}
B^\nu_{s,b}(L,q)=\sum_{j=-\infty}^{\infty}\Biggl\{&
q^{\,j((2j+1)(2\nu+3)-2s)}
\qbin{L}{(2\nu+3)j+(L+b-s)/2}\\
&-
q^{\,(2j+1)((2\nu+3)j+s)}
\qbin{L}{(2\nu+3)j+(L+b+s)/2}
\Biggr\}.
\end{align*}
This is a finite sum, since the $q$-binomial coefficients vanish for $|j|$ sufficiently large.  Put $\mathbf e_0=0$, and let $\mathbf e_1,\dots,\mathbf e_\nu$ be the standard basis vectors. Since $S_j(K\mathbf e_1)=K$ for all $j$, the Foda-Quano theorem, as stated in \cite{BD}, gives
\begin{equation}\label{eq:FQ}
G_s(K\mathbf e_1,q)=\widetilde F^\nu_s(K,q),
\qquad K\ge0,\quad 1\le s\le\nu+1.
\end{equation}

The scalar case $\bl=(L,0,\dots,0)$ and $\tM=(M,0,\dots,0)$, where $0\le M\le L$, of \eqref{eq:gen} is the Berkovich-Paule identity \cite{BP1,BP2} (Theorem 3.1 of \cite{BD}).  Since $S_j(\bl)=L$ and $M_1=M$, $M_2=\cdots=M_\nu=0$, it reads, by \eqref{eq:FQ},
\begin{equation}\label{eq:BP}
\sum_{\bn\in\Z_{\ge0}^\nu}
q^{\sum_jN_j^2-MN_1}
\prod_{j=1}^{\nu}\qbin{n_j+L-2T_j}{n_j}
=\sum_{s=1}^{\nu+1}\widetilde F^\nu_s(M,1/q)
\widetilde F^\nu_s(L-M,q).
\end{equation}

We take \eqref{eq:BP} as the base case to which the proof below reduces.  Put
\[
Q(\mathbf u)=\frac14\sum_{j=1}^{\nu}L_j(\mathbf u)^2.
\]
The recurrence at the heart of the proof is, for $1\le A\le\nu-1$ and $u_A\ge2$,
\begin{equation}\label{RA}
F(\mathbf u)=F(\mathbf u-2\mathbf e_A+\mathbf e_{A-1}+\mathbf e_{A+1})+q^{S_A(\mathbf u)-A}F(\mathbf u-2\mathbf e_A).
\end{equation}
Both sides of \eqref{eq:gen} satisfy \eqref{RA} in $\mathbf u$, the same degree bound, and a symmetry exchanging $\mathbf u$ and $\mathbf b$.  These properties reduce \eqref{eq:gen} to the scalar Berkovich-Paule identity.

\section{Proof of Conjecture 3.2}

\begin{lemma}\label{lem:rec}
$P$ and $\Lambda$, as functions of $\mathbf u$ with $\mathbf b$ fixed, satisfy recurrence \eqref{RA}.
\end{lemma}

\begin{proof}
First take $F(\mathbf l)=G_s(\mathbf l,q)$, with $\mathbf l$ arbitrary, and write $m_j=S_j(\mathbf l)-\alpha_{j,s-1}-2T_j$, with $m_0=0$.  Fix $A\le\nu-1$, $l_A\ge2$, and apply the $q$-Pascal rule
\[
\qbin{n+m}{n}=\qbin{n+m-1}{n}+q^m\qbin{n+m-1}{n-1}
\]
to the $A$th factor.  Under our convention this holds for all integers $n,m$, except $n=m=0$; that exceptional case does not occur in a nonzero summand.  Indeed, taking second differences gives
\[
2n_A=l_A+\delta_{A,s-1}+m_{A-1}+m_{A+1}-2m_A,
\]
using $S_{A-1}+S_{A+1}-2S_A=-l_A$ and the kink of $\alpha_{j,s-1}$ at $j=s-1$.  If the other factors are nonzero, then $m_{A\pm1}\ge0$, so $n_A=m_A=0$ would imply $0\ge l_A\ge2$; if another factor vanishes, the summand is zero anyway.

In the first Pascal term only $m_A$ changes, to $m_A-1$.  This is $S_A\mapsto S_A-1$ with all other $S_j$ fixed, corresponding to $\mathbf l\mapsto\mathbf l-2\mathbf e_A+\mathbf e_{A-1}+\mathbf e_{A+1}$.  In the second term put $n_A=n'_A+1$. Then $N_i=N'_i+1$ for $i\le A$ and $T_j=T'_j+\min(j,A)$. Under $\mathbf l\mapsto\mathbf l-2\mathbf e_A$, we have $S_j\mapsto S_j-2\min(j,A)$, so every $m_j$ becomes the same function of $(\mathbf l-2\mathbf e_A,\bn')$ as before.  The additional power of $q$ is
\[
\sum_{i\le A}(2N'_i+1)+\alpha_{A,s-1}+m_A=S_A(\mathbf l)-A.
\]
Thus $G_s$ satisfies \eqref{RA}, and so does $P$ in $\mathbf u$.

For $\Lambda$, repeat the argument with $\alpha_{j,s-1}=0$ and the linear form $-\sum_jM_jN_j$.  Here $m_j=S_j(\bl)-2T_j$ and $l_A=u_A+b_A\ge u_A\ge2$, so the exceptional case is excluded as above.  The first term corresponds to $\mathbf u\mapsto\mathbf u-2\mathbf e_A+\mathbf e_{A-1}+\mathbf e_{A+1}$ with $\mathbf b$ fixed.  In the second term the binomials are those of $\Lambda(\mathbf u-2\mathbf e_A,\mathbf b;q)$, and the gained power is
\[
\sum_{i\le A}(2N'_i+1)-\sum_{i\le A}M_i+m_A
=S_A(\bl)-A-\sum_{i\le A}M_i=S_A(\mathbf u)-A,
\]
since $\sum_{i\le A}M_i=S_A(\mathbf b)$.  Hence $\Lambda$ satisfies \eqref{RA}.
\end{proof}

\begin{lemma}\label{lem:deg}
$\deg_qG_s(\mathbf u,q)\le Q(\mathbf u)$ and $\deg_q\Lambda(\mathbf u,\mathbf b;q)\le Q(\mathbf u)$. Consequently, $\deg_q(\Lambda-P)\le Q(\mathbf u)$.
\end{lemma}

\begin{proof}
The exponent of a summand of $G_s(\mathbf u,q)$ is
\[
\sum_jN_j^2+\sum_{j\ge s}N_j+\sum_jn_jm_j,
\qquad m_j=S_j(\mathbf u)-\alpha_{j,s-1}-2T_j.
\]
By summation by parts,
\[
\sum_jn_jm_j=\sum_jN_j(m_j-m_{j-1}),\qquad
m_j-m_{j-1}=L_j(\mathbf u)-[j\ge s]-2N_j.
\]
Thus the total exponent is
\[
\sum_jN_j(L_j(\mathbf u)-N_j)
=Q(\mathbf u)-\sum_j\Bigl(N_j-\frac12L_j(\mathbf u)\Bigr)^2
\le Q(\mathbf u).
\]
For $\Lambda$, the summand degree is $\sum_jN_j^2-\sum_jM_jN_j+\sum_jn_jm_j$, where $m_j=S_j(\bl)-2T_j$.  Now $m_j-m_{j-1}=L_j(\bl)-2N_j$, and the total degree becomes
\[
\sum_jN_j(L_j(\bl)-M_j-N_j)
=\sum_jN_j(L_j(\mathbf u)-N_j)\le Q(\mathbf u),
\]
because $L_j(\mathbf b)=M_j$.  Finally, $G_s(\mathbf b,q)$ is a polynomial in $q$, so $\deg_qG_s(\mathbf b,1/q)\le0$ and $\deg_qP\le Q(\mathbf u)$.
\end{proof}

\begin{lemma}[Uniqueness]\label{lem:unique}
Let $D(\mathbf u)$, $\mathbf u\in\Z_{\ge0}^\nu$, be Laurent polynomials satisfying \eqref{RA} for all $1\le A\le\nu-1$ and $u_A\ge2$, with $\deg D(\mathbf u)\le Q(\mathbf u)+C$, where $C$ is independent of $\mathbf u$.  If $D(K\mathbf e_1)=0$ for all $K\ge0$, then $D\equiv0$.
\end{lemma}

\begin{proof}
Induct on $r$ to show $D(\mathbf u)=0$ whenever $u_k=0$ for $k>r$.  The case $r=1$ is the hypothesis (and is the whole assertion if $\nu=1$).  Assume the claim for $r$ where $1\le r\le \nu-1$ and consider $\mathbf u$ with $u_k=0$ for $k>r+1$.  Induct on $c=u_{r+1}$; the case $c=0$ is the induction hypothesis. Henceforth $c\ge 1$.

\emph{Step 1: $D(\mathbf u)=0$ if $r=1$ or $u_{r-1}\ge1$.}
Apply \eqref{RA} with $A=r$ at $\mathbf u^*=\mathbf u-\mathbf e_{r-1}-\mathbf e_{r+1}+2\mathbf e_r$.  The recurrence reads
\[
D(\mathbf u^*)=D(\mathbf u)+q^{(\cdots)}D(\mathbf u^*-2\mathbf e_r).
\]
Both $\mathbf u^*$ and $\mathbf u^*-2\mathbf e_r$ have $(r+1)$st entry $c-1$, with all later entries zero, so both values vanish by induction.

\emph{Step 2: Suppose $r\ge2$ and $u_{r-1}=0$.}  Write $B=r-1$ and apply \eqref{RA} at $\mathbf u+2\mathbf e_B$.  By Step~1 the left side vanishes, and with
$\mathbf u^+=\mathbf u+\mathbf e_{B-1}+\mathbf e_{B+1}$ we get
\[
D(\mathbf u^+)=-q^{S_B(\mathbf u+2\mathbf e_B)-B}D(\mathbf u).
\]
A direct calculation gives
\[
Q(\mathbf u+2\mathbf e_B)-Q(\mathbf u)
=S_B(\mathbf u+2\mathbf e_B)-B,\qquad
Q(\mathbf u^+)=Q(\mathbf u+2\mathbf e_B)-\frac12,
\]
since $u_B=0$.  Hence, if $D(\mathbf u)\ne0$,
\[
\deg D(\mathbf u^+)-Q(\mathbf u^+)
=\deg D(\mathbf u)-Q(\mathbf u)+\frac12.
\]
The vector $\mathbf u^+$ again has $B$th entry zero and $(r+1)$st entry $c$, so the same step can be iterated.  After $h$ iterations the degree excess over $Q$ has increased by $h/2$, contradicting the fixed bound $C$.  Therefore $D(\mathbf u)=0$.
\end{proof}

\begin{examples}
We illustrate Lemma~\ref{lem:unique} and its proof for $\nu=2$ and $\nu=3$.
\begin{enumerate}
\item Let $\nu=2$.  Only $A=1$ occurs in \eqref{RA}, and only Step~1 is needed.  Taking $\mathbf u^*=(u_1+2,c-1)$ there gives, for $c\ge1$,
\[
D(u_1,c)=D(u_1+2,c-1)-q^{u_1+c}D(u_1,c-1).
\]
Repeated use of this relation expresses every value of $D$ in terms of the boundary values $D(K,0)$.  For instance,
\begin{align*}
D(0,1)&=D(2,0)-q\,D(0,0),\\
D(0,2)&=D(4,0)-(q^2+q^3)D(2,0)+q^3D(0,0).
\end{align*}
Thus $D(K,0)=0$ for all $K\ge0$ forces $D\equiv0$.  The degree bound is not used when $\nu=2$.
\item Let $\nu=3$ and suppose that $D(K,0,0)=0$ for all $K\ge0$. As in (1), Step~1 with $A=1$ gives $D(u_1,u_2,0)=0$ for all $u_1,u_2\ge0$.  For $u_3=1$ and $u_1\ge1$, Step~1 with $A=2$ gives
\[
D(u_1,u_2,1)=D(u_1-1,u_2+2,0)-q^{u_1+2u_2+1}D(u_1-1,u_2,0)=0.
\]
This argument does not reach the values $D(0,k,1)$, and here Step~2 is needed.  Applying \eqref{RA} with $A=1$ at $(2,k,1)$, where the left side vanishes, we get
\[
D(0,k+1,1)=-q^{k+2}D(0,k,1),\qquad\text{so}\qquad
D(0,k,1)=(-1)^kq^{k(k+3)/2}D(0,0,1).
\]
On the other hand, $Q(0,k,1)=\frac12k^2+k+\frac34$.  Hence, if $D(0,0,1)\ne0$, then
\[
\deg D(0,k,1)-Q(0,k,1)=\deg D(0,0,1)+\frac k2-\frac34,
\]
which is unbounded as $k\to\infty$, contrary to the degree hypothesis. Therefore $D(0,k,1)=0$ for all $k\ge0$.
\item The degree hypothesis cannot be omitted when $\nu=3$.  By \eqref{RA}, a solution $D$ is determined by its values at the points $(\varepsilon_1,\varepsilon_2,c)$ with $\varepsilon_1,\varepsilon_2\in\{0,1\}$ and $c\ge0$, and these values may be prescribed arbitrarily, since the reductions with $A=1$ and $A=2$ commute. Give $\mathbf u$ the weight $u_1+2u_2+3u_3$. In \eqref{RA} the first term on the right has the same weight as $\mathbf u$, and the second has smaller weight. Hence $D(K,0,0)$ is the value of $D$ at a single point $(\varepsilon_1,\varepsilon_2,c)$ of weight $K$, with coefficient $1$, plus a combination of values at such points of smaller weight. The conditions $D(K,0,0)=0$ can therefore be solved successively for $K=0,1,2,\dots$. For $K=3$ the point is $(1,1,0)$, so $D(0,0,1)$ remains free.  Setting $D(0,0,1)=1$ gives a nonzero solution of \eqref{RA} with $D(K,0,0)=0$ for all $K\ge0$.  By (2), it satisfies $D(0,k,1)=(-1)^kq^{k(k+3)/2}$ and so violates every bound of the form $Q(\mathbf u)+C$.
\end{enumerate} 
\end{examples}

\begin{lemma}[Symmetry]\label{lem:sym}
\begin{gather*}
\Lambda(\mathbf u,\mathbf b;1/q)=\Lambda(\mathbf b,\mathbf u;q),\qquad P(\mathbf u,\mathbf b;1/q)=P(\mathbf b,\mathbf u;q).
\end{gather*}
\end{lemma}

\begin{proof}
The second identity follows immediately from the definition. For the first, use
\[
\begin{bmatrix}n+m\\ n\end{bmatrix}_{1/q}
=q^{-nm}\qbin{n+m}{n},\qquad m_j=S_j(\bl)-2T_j.
\]
Since
\[
\sum_jn_jm_j=\sum_jN_j(L_j(\bl)-2N_j),
\]
the summand of $\Lambda(\mathbf u,\mathbf b;1/q)$ becomes
\[
q^{\sum_jN_j^2-\sum_jL_j(\mathbf u)N_j}
\prod_j\qbin{n_j+m_j}{n_j},
\]
which is the summand of $\Lambda(\mathbf b,\mathbf u;q)$: its linear coefficients are $L_j(\mathbf u)$, and the binomial tops depend only on $\bl=\mathbf u+\mathbf b$.
\end{proof}

\begin{theorem}[Conjecture 3.2 of \cite{BD}]\label{thm:main}
For $\mathbf u,\mathbf b\in\Z_{\ge0}^\nu$,
\[
\Lambda(\mathbf u,\mathbf b;q)=P(\mathbf u,\mathbf b;q).
\]
\end{theorem}

\begin{proof}
Put
\[
D(\mathbf u,\mathbf b;q)=\Lambda(\mathbf u,\mathbf b;q)
-P(\mathbf u,\mathbf b;q).
\]
First establish the scalar boundary $D(K\mathbf e_1,K'\mathbf e_1;q)=0$ for all $K,K'\ge0$. For $\mathbf u=K\mathbf e_1$ and $\mathbf b=K'\mathbf e_1$, $\bl=(K+K',0,\dots,0)$, $M_1=K'$ and $M_2=\cdots=M_\nu=0$, so $S_j(\bl)=K+K'$ for every $j$.  By \eqref{eq:FQ},
\[
P(K\mathbf e_1,K'\mathbf e_1;q)
=\sum_{s=1}^{\nu+1}\widetilde F^\nu_s(K,q)
\widetilde F^\nu_s(K',1/q),
\]
and $\Lambda=P$ is exactly the Berkovich--Paule identity
\eqref{eq:BP}, with $L=K+K'$ and $M=K'$.

Fix $K\ge0$ and set $H_K(\mathbf b;q)=D(K\mathbf e_1,\mathbf b;q)$. By Lemma~\ref{lem:sym},
\[
H_K(\mathbf b;q)=D(\mathbf b,K\mathbf e_1;1/q).
\]
Lemma~\ref{lem:rec}, applied in the first argument, shows that $H_K$ satisfies \eqref{RA} in $\mathbf b$ with parameter $1/q$. For a non-zero Laurent polynomial $f(q)=\sum_{j=m}^{n}a_jq^j$ with $a_ma_n\ne0$, define $\deg_qf=n$ and $\deg_{1/q}f=-m$, and set the degree of zero to $-\infty$.  Thus substitution $q\mapsto1/q$ interchanges these degree conventions.  Lemma~\ref{lem:deg} gives
\[
\deg_{1/q}H_K(\mathbf b;q)
=\deg_qD(\mathbf b,K\mathbf e_1;q)\le Q(\mathbf b).
\]
The boundary values $H_K(K'\mathbf e_1;q)$ vanish by the scalar case. Lemma~\ref{lem:unique}, with parameter $1/q$ and $C=0$, therefore gives $H_K(\mathbf b;q)=0$ for every $\mathbf b$. Since $K$ is arbitrary, $D(K\mathbf e_1,\mathbf b;q)=0$ for all $K,\mathbf b$.

Now fix $\mathbf b$.  Lemmas~\ref{lem:rec} and \ref{lem:deg} show that $D(\mathbf u,\mathbf b;q)$ satisfies \eqref{RA} in $\mathbf u$ and $\deg_qD(\mathbf u,\mathbf b;q)\le Q(\mathbf u)$. Its boundary values vanish by the preceding paragraph.  A second application of Lemma~\ref{lem:unique}, now in $\mathbf u$ with $C=0$, yields $D(\mathbf u,\mathbf b;q)=0$ for all $\mathbf u,\mathbf b$.
\end{proof}

\begin{corollary}[Conjecture 4.1 of \cite{BD}]
For $M_1\ge\cdots\ge M_\nu\ge0$,
\begin{equation}\label{eq:Mversion}
\sum_{\bn\in\Z_{\ge0}^\nu}
\frac{q^{\sum_jN_j^2-\sum_jM_jN_j}}
{(q)_{n_1}\cdots(q)_{n_\nu}}
=\sum_{s=1}^{\nu+1}G_s(\tM,1/q)
\prod_{\substack{j\ge1\\j\not\equiv0,\pm s\ (\mathrm{mod}\ 2\nu+3)}}
\frac1{1-q^j}.
\end{equation}
Here $G_s(\tM,q)=I_s(\tM;q)$, the supernomial expression used in \cite[Section~4]{BD}, by the Schilling-Warnaar identity \cite{SW}. Explicitly, for $\boldsymbol l=(l_1,\dots,l_\nu)$ and $L_r=l_r+\cdots+l_\nu$, the $q$-supernomial coefficient is
\[
\begin{bmatrix}\boldsymbol l\\ a\end{bmatrix}_q
=\sum_{\substack{j_1,\dots,j_\nu\\
j_1+\cdots+j_\nu=a+\frac12(l_1+2l_2+\cdots+\nu l_\nu)}}
q^{\sum_{r=2}^{\nu}j_{r-1}(L_r-j_r)}
\qbin{l_\nu}{j_\nu}\qbin{l_{\nu-1}+j_\nu}{j_{\nu-1}}
\cdots\qbin{l_1+j_2}{j_1}.
\]
Moreover,
\begin{align*}
I_s(\tM;q)=\sum_{j=-\infty}^{\infty}\Biggl\{&
q^{\,j((2j+1)(2\nu+3)-2s)}
\begin{bmatrix}\tM\\ (2\nu+3)j+(\nu+1+a-s)/2\end{bmatrix}_q\\
&-
q^{\,(2j+1)((2\nu+3)j+s)}
\begin{bmatrix}\tM\\ (2\nu+3)j+(\nu+1+a+s)/2\end{bmatrix}_q
\Biggr\},
\end{align*}
where $a\in\{0,1\}$ is determined by $a\equiv\sum_{i=1}^{\nu}M_i+\nu+1+s\pmod2$.
\end{corollary}

\begin{proof}
Take the limit $l_\nu\to\infty$ in \eqref{eq:gen}, keeping $l_1,\dots,l_{\nu-1}$ fixed and $l_j\ge\widetilde M_j$ for $j<\nu$. Then $u_\nu=l_\nu-\widetilde M_\nu\to\infty$. For each $j$,
\[
S_j(\bl)\ge jl_\nu,\qquad S_j(\bl-\tM)\ge j(l_\nu-M_\nu),
\]
so all upper parameters in the $q$-binomial coefficients tend to infinity for each fixed $\bn$.

For fixed $n\ge0$,
\[
\qbin{m+n}{n}\equiv\frac1{(q)_n}\pmod{q^{m+1}},
\]
and its coefficients are nonnegative and bounded coefficient-wise by those of $1/(q)_n$. On the left of \eqref{eq:gen}, the summand exponent is $E(\bn)=\sum_jN_j^2-\sum_jM_jN_j$. Since the $M_j$ are fixed, there is a constant $C_{\mathbf M}$ such that
\[
E(\bn)\ge\frac12\sum_jN_j^2-C_{\mathbf M}.
\]
Thus, for any fixed degree, only finitely many $\bn$ contribute, uniformly in $l_\nu$.  Similarly, the exponent in a summand of $G_s(\mathbf u,q)$ is $\sum_jN_j^2+\sum_{j\ge s}N_j$, which bounds the contributing vectors independently of $l_\nu$.  Hence the left side of \eqref{eq:gen} and each $G_s(\mathbf u,q)$ converge coefficient-wise.

The limiting left side is the left side of \eqref{eq:Mversion}, and the limit of $G_s(\mathbf u,q)$ is the Andrews-Gordon fermionic series.  By Andrews' identity \cite{Andrews}, this series equals the product in \eqref{eq:Mversion}. The product is invariant under $s\mapsto2\nu+3-s$; applying this index substitution to the terms in \cite[Eq.~(5.7)]{BP2} whose indices are at least $\nu+2$ gives \eqref{eq:Mversion}.
\end{proof}

\section*{Acknowledgements}

We thank Ae Ja Yee and Jihyeug Jang for their kind interest in this work.


\begin{thebibliography}{9}
\bibitem{Andrews} G.~E. Andrews, An analytic generalization of the
Rogers--Ramanujan identities for odd moduli,
\emph{Proc. Nat. Acad. Sci. USA} \textbf{71} (1974), 4082--4085.
\bibitem{BD} A. Berkovich and A. Dhar, $\vec M$-versions of
Andrews--Gordon identities revisited, \href{https://arxiv.org/abs/2609.07490}{arXiv:2609.07490}.
\bibitem{BP1} A. Berkovich and P. Paule, Variants of the
Andrews--Gordon identities, \emph{Ramanujan J.} \textbf{5} (2001),
391--404.
\bibitem{BP2} A. Berkovich and P. Paule, Lattice Paths,
$q$-Multinomials and Two Variants of the Andrews--Gordon
Identities, \emph{Ramanujan J.} \textbf{5} (2001), 409--425.
\bibitem{FQ} O. Foda and Y.~H. Quano, Polynomial identities of the
Rogers--Ramanujan type, \emph{Internat. J. Modern Phys. A}
\textbf{10} (1995), 2291--2315.
\bibitem{Gordon} B. Gordon, A combinatorial generalization of the
Rogers--Ramanujan identities, \emph{Amer. J. Math.} \textbf{83}
(1961), 393--399.
\bibitem{SW} A. Schilling and S.~O. Warnaar, Supernomial
coefficients, polynomial identities and $q$-series,
\emph{Ramanujan J.} \textbf{2} (1998), 459--494.
\bibitem{Warnaar97} S.~O. Warnaar, The Andrews--Gordon identities
and $q$-multinomial coefficients, \emph{Comm. Math. Phys.}
\textbf{184} (1997), 203--232.
\end{thebibliography}
\end{document}